\documentclass[a4paper, 12pt, reqno]{amsart}

\usepackage[utf8]{inputenc}
\IfFileExists{t2aenc.def}{\usepackage[T1,T2A]{fontenc}}{\usepackage[T1]{fontenc}}
\usepackage[english]{babel}
\usepackage{xcolor}
\usepackage{amscd, amsfonts, amsmath, amssymb, amsthm}
\usepackage[shortlabels]{enumitem}
\setlist[enumerate]{label=\normalfont{(\arabic*)}}
\usepackage[colorlinks=true, linkcolor=blue, citecolor=blue]{hyperref}
\IfFileExists{stmaryrd.sty}{\usepackage{stmaryrd}}{}
\usepackage{tikz-cd}
\usepackage[all]{xy}

\usepackage{euscript}
\usepackage{makecell}
\usepackage{xifthen}

\newcommand{\insertText}[2][]{%
    \ifthenelse{\isempty{#1}}{%
        \quad \text{#2} \quad%
    }{%
        #1 \text{#2} #1%
    }%
}

\renewcommand{\le}{\leqslant}

\theoremstyle{definition}
\newtheorem{definition}{Definition}
\newtheorem{example}{Example}

\theoremstyle{plain}
\newtheorem{corollary}{Corollary}
\newtheorem{lemma}{Lemma}

\newtheorem{proposition}{Proposition}
\newtheorem{theorem}{Theorem}
\newtheorem{conjecture}{Conjecture}

\theoremstyle{remark}

\begin{document}


\date{}
\title[1-Parameter Modules over Finite-Dimensional Local Algebras]{1-Parameter Modules over Finite-Dimensional Local Algebras}

\author{Vladimir Konyshev}

\address{Faculty of Computer Science, HSE University,
11 Pokrovsky Bulvar, Moscow 109028, Russia}
\email{konyshev.vd@gmail.com}

\begin{abstract}
We study finite-dimensional commutative local algebras over an algebraically closed field of characteristic zero admitting a faithful finite-dimensional module whose variety of submodules of any fixed dimension has dimension at most one. We prove that the minimal number of generators of such an algebra is at most four and classify the algebras attaining this bound. We also give a complete classification of faithful cyclic 1-parameter modules.
\end{abstract}


\maketitle

\section{Introduction}

Let $\Bbbk$ be an algebraically closed field of characteristic zero. Throughout the paper, by an algebra $\mathbf A$ we mean a finite-dimensional associative commutative algebra with identity over the field $\Bbbk$. We further assume that $\mathbf A$ is local, with the unique maximal ideal $\mathfrak m$. Since $\mathbf A/\mathfrak m$ is a finite-dimensional division algebra over the algebraically closed field $\Bbbk$, we have $\mathbf A/\mathfrak m \cong \Bbbk.$ Hence, $\mathbf A=\Bbbk\oplus\mathfrak m$ as a vector space over $\Bbbk$. All modules considered in this paper are finite-dimensional over $\Bbbk$.

One way to assess the complexity of a mathematical object is to study its simplest realizations or representations. For an algebra, such realizations are provided by faithful modules over it. Once a measure of module complexity has been chosen, one can assess the complexity of the algebra itself by minimizing this measure over its faithful finite-dimensional modules.

The following problem from linear algebra suggests one possible choice of such a measure. Given an operator $T$ on a finite-dimensional vector space $\mathbb V$, one can study families of its invariant subspaces. In particular, one may ask which nilpotent operators have only finitely many invariant subspaces. The answer is elementary: a nilpotent operator has this property if and only if its Jordan normal form consists of a single block.

An analogous approach can be applied to modules over algebras.  The submodules of an $\mathbf A$-module $M$ are precisely the subspaces invariant under the action of every element of $\mathbf A$. If $M$ is faithful, the action identifies $\mathbf A$ with the
unital algebra generated by a family of pairwise commuting
nilpotent operators on $M$, corresponding to generators of
the maximal ideal $\mathfrak m$. For each integer $0\leq r\leq\dim_{\Bbbk}M$, the $r$-dimensional $\mathbf A$-submodules of $M$ form a closed subvariety of the Grassmannian $\operatorname{Gr}(r,M)$. Its dimension measures the number of parameters in families of $r$-dimensional submodules. Thus a natural measure of the complexity of a module is the maximum dimension of these varieties. This leads to the following definition.

\begin{definition}
A finite-dimensional $\mathbf A$-module $M$ is called \textit{$k$-parameter} if, for every integer $r\geq0$, the variety
$\operatorname{Sub}_r(M)\doteqdot\{N\in\operatorname{Gr}(r,M)\mid N\text{ is an }\mathbf A\text{-submodule of }M\}$
has dimension at most $k$. Equivalently, under the Pl\"ucker embedding $\operatorname{Gr}(r,M)\hookrightarrow\mathbb P(\Lambda^r M)$, the points corresponding to $r$-dimensional $\mathbf A$-submodules of $M$ form a subvariety of dimension at most~$k$.
\end{definition}
For background on Grassmannians and the Pl\"ucker embedding,
see~\cite[Chapter~1, Section~1.8]{Humphreys}.

The geometry of varieties of submodules has been extensively studied in the context of quiver representations. Caldero and Reineke~\cite{CalderoReineke2008} investigated various geometric properties of quiver Grassmannians, including their smoothness and Euler characteristics. Moreover, Reineke~\cite{Reineke} proved that every projective variety can be realized as a quiver Grassmannian. These results illustrate the complexity of varieties of submodules in general and motivate the study of classes of modules for which their dimensions are bounded.

Since the field $\Bbbk$ is infinite, the 0-parameter condition is equivalent to finiteness of the set of all submodules. For finite-dimensional commutative local algebras, this case admits a complete description: a faithful 0-parameter module exists if and only if the algebra $\mathbf A$ is isomorphic to $\Bbbk[x]/(x^{n+1})$ for some integer $n\geq0$. Moreover, every such faithful module is isomorphic to the regular module of the algebra itself. Thus, in each dimension, there is exactly one algebra, up to isomorphism, admitting a faithful 0-parameter module; see Corollary~\ref{zero-parameters-case}.

In this paper, we consider the next case: algebras admitting faithful 1-parameter modules. We prove that a finite-dimensional commutative local algebra admitting a faithful 1-parameter module can be generated by at most four elements, and classify the algebras for which four generators are necessary. We also give complete classifications of faithful cyclic 1-parameter modules and of faithful 1-parameter modules over algebras generated by one element.

The paper is organized as follows.
In Section~\ref{sec:general-properties}, we establish general
properties of the parameter condition and prove the bound on the
number of algebra generators.
Sections~\ref{sec:cyclic-case} and~\ref{sec:one-generator} contain
the classifications of faithful cyclic 1-parameter modules and
faithful 1-parameter modules over algebras generated by a single
element, respectively.
Finally, Section~\ref{sec:four-generators} is devoted to the
classification of the algebras attaining the bound. 

\section*{\centering Acknowledgements}

The author thanks Ivan Arzhantsev for suggesting the problem and for his interest in this work.

\section*{\centering AI Declaration}

The author used GPT-6 Sol (OpenAI) to assist with language editing of the manuscript. All mathematical results presented in this paper were
obtained by the author, who takes full responsibility
for its content.

\section{General properties of 1-parameter  modules} \label{sec:general-properties}

Let us begin our study of algebras admitting faithful 1-parameter
modules by establishing some general properties of $k$-parameter modules.

\begin{proposition} \label{one_param_subfactors}
Let $M$ be a $k$-parameter $\mathbf A$-module and $N\subseteq M$ be a submodule. Then both $N$ and $M/N$ are $k$-parameter.
\end{proposition} 
\begin{proof}
First, consider the natural embedding $\Lambda^r N\hookrightarrow\Lambda^r M.$ Under the corresponding embedding $\mathbb P(\Lambda^r N)\hookrightarrow\mathbb P(\Lambda^r M),$ the variety of $r$-dimensional submodules of $N$ is the intersection of $\mathbb P(\Lambda^r N)$ with the variety of $r$-dimensional submodules of $M$. Hence its dimension is at most $k$.

Now let $d=\dim N$ and choose a basis $e_1,\ldots,e_d$ of $N$. There is a linear embedding of $\Bbbk$-vector spaces $\Lambda^r(M/N)\hookrightarrow\Lambda^{r+d}M$ given by
$
\overline{f}_1\wedge\cdots\wedge\overline{f}_r\mapsto f_1\wedge\cdots\wedge f_r\wedge e_1\wedge\cdots\wedge e_d,
$
where $f_i\in M$ are arbitrary representatives of $\overline{f}_i\in M/N$. This map is well defined, since replacing any $f_i$ by $f_i+n$, where $n\in N$, does not change the image. A change of basis in $N$ multiplies this map by a nonzero scalar from $\Bbbk$, and therefore does not affect its projectivization.

Thus we obtain an embedding $\mathbb P(\Lambda^r(M/N))\hookrightarrow\mathbb P(\Lambda^{r+d}M).$
Under this embedding, the variety of $r$-dimensional submodules of $M/N$ is identified with the variety of $(r+d)$-dimensional submodules of $M$ containing $N$. Hence it is a closed subvariety of the variety of  $(r+d)$-dimensional submodules of $M$, and therefore has dimension at most $k$.
\end{proof}

To each $\mathbf A$-module $M$, we associate a submodule called
the \textit{socle} of $M$, denoted by $\operatorname{Soc}(M)$
and defined by (see~\cite{DrozdKirichenko})
$$ \operatorname{Soc}(M) \doteqdot (0 :_M \mathfrak m) = \{ m \in M \mid xm = 0 \quad \forall x \in  \mathfrak m\}. $$
For $\mathbf A$ considered as an $\mathbf A$-module, this gives the standard definition $ \operatorname{Soc} \mathbf A = \operatorname{Ann}(\mathfrak m). $

\begin{corollary} \label{filtration}
Every $k$-parameter $\mathbf A$-module $M$ can be generated by at most
$\lfloor\sqrt{4k+1}\rfloor$ elements and
$\dim_{\Bbbk}\operatorname{Soc}(M)\le\lfloor\sqrt{4k+1}\rfloor$.
\end{corollary}

\begin{proof}
Consider the submodule $\mathfrak mM$. By Nakayama's Lemma (see \cite{AtiyahMacdonald,Eisenbud}), $\dim_{\Bbbk}(M/\mathfrak mM)$ is equal to the minimal number
of generators of $M$. By Proposition~1, the
quotient $M/\mathfrak mM$ is $k$-parameter. Since
$\mathbf A=\Bbbk\oplus\mathfrak m$ and $\mathfrak m$ acts
trivially on $M/\mathfrak mM$, every linear subspace of
$M/\mathfrak mM$ is an $\mathbf A$-submodule.

Thus,
$$
\dim\operatorname{Gr}\!\left(
\left\lfloor\frac{\dim_{\Bbbk}(M/\mathfrak mM)}{2}\right\rfloor,
M/\mathfrak mM
\right)
=
\left\lfloor
\frac{\bigl(\dim_{\Bbbk}(M/\mathfrak mM)\bigr)^2}{4}
\right\rfloor
\le k,
$$
which implies that
$\dim_{\Bbbk}(M/\mathfrak mM)\le\lfloor\sqrt{4k+1}\rfloor$.
Since $\mathfrak m$ also acts trivially on $\operatorname{Soc}(M)$,
the same argument gives
$\dim_{\Bbbk}\operatorname{Soc}(M)\le\lfloor\sqrt{4k+1}\rfloor$.
\end{proof}

\begin{corollary}\label{zero-parameters-case}
Let $\mathbf A$ be a finite-dimensional commutative local algebra admitting a faithful 0-parameter module. Then $\mathbf A\cong\Bbbk[x]/(x^{n+1})$ for some integer $n\geq0$.
\end{corollary}

\begin{proof}
Let $M$ be a faithful 0-parameter $\mathbf A$-module. By Corollary ~\ref{filtration}, $M$ is cyclic, so $M=\mathbf A v$ for some $v\in M$. Thus $M\cong\mathbf A$ as $\mathbf A$-modules, and the regular
$\mathbf A$-module (that is, $\mathbf A$ viewed as a module
over itself) is $0$-parameter. The ideal $\mathfrak m$, being a submodule of $\mathbf A$, is also 0-parameter. Applying Corollary~\ref{filtration} once more, we obtain $\mathfrak m=\mathbf A t$ for some $t\in\mathfrak m$. Since $\mathbf A=\Bbbk\cdot1+\mathbf A t$ and $t$ is nilpotent, successive substitution gives $\mathbf A=\Bbbk[t]$. Therefore $\mathbf A\cong\Bbbk[x]/(x^{n+1})$, where $n+1$ is the nilpotency index of $t$.
\end{proof}

From now on, we concentrate on 1-parameter  modules.

\begin{lemma}\label{line_criteria}

Suppose that there exist finitely many pairs of $\mathbf A$-submodules
$N_i\subset L_i\subset M$ with
$\dim_{\Bbbk}L_i-\dim_{\Bbbk}N_i=2$, and finitely many submodules
$M_1,\ldots,M_s $ in $ M$, such that every submodule $M'\subseteq M$
either satisfies $N_i\subseteq M'\subseteq L_i$ for some $i$, or is
equal to $M_j$ for some $j$. Then $M$ is 1-parameter.
\end{lemma}

\begin{proof}
For each pair $N_i\subset L_i$, the subspaces $V$ satisfying
$N_i\subsetneq V\subsetneq L_i$ correspond to the points of the
projective line $\mathbb P(L_i/N_i) \hookrightarrow \mathbb P(\Lambda^{\dim_\Bbbk L_i - 1} (M))$.

Now fix a dimension $d$. For each pair $(N_i,L_i)$, the
$d$-dimensional submodules between $N_i$ and $L_i$ lie on this line
if $d=\dim_{\Bbbk}N_i+1$. If $d$ is the dimension of $N_i$ or $L_i$,
there is only one such submodule; otherwise there are none. The
submodules $M_1,\ldots,M_s$ contribute finitely many additional
points. Thus the variety of $d$-dimensional submodules of $M$ is
contained in a finite union of projective lines and points, and
hence has dimension at most $1$. Since this holds for every $d$,
the module $M$ is 1-parameter.
\end{proof}

\begin{conjecture}\label{conj_line_criteria}
Let $M$ be a 1-parameter  $\mathbf A$-module. Then there exist finitely many
pairs of $\mathbf A$-submodules $N_i\subset L_i\subset M$ with
$\dim_{\Bbbk}(L_i/N_i)=2$, and finitely many submodules
$M_1,\ldots,M_s\subset M$, such that every submodule $M'\subseteq M$
either satisfies $N_i\subseteq M'\subseteq L_i$ for some $i$, or is
equal to $M_j$ for some $j$.
\end{conjecture}

This conjecture is motivated by the fact that all 1-parameter  modules considered in this paper have the stated property, and the author is not aware of any counterexamples.

\begin{proposition} \label{huge_cyclic_submodule}
Let $M$ be a non-cyclic 1-parameter  $\mathbf A$-module. Then there exists a cyclic submodule $\mathbf A x$ such that
$$
M\supsetneq \mathbf A x\supsetneq \mathfrak mM.
$$
\end{proposition}
\begin{proof}
By Corollary~\ref{filtration}, $M$ can be generated by at most two elements. Since $M$ is not cyclic, we have $\dim_{\Bbbk}(M/\mathfrak mM)=2$. Therefore the submodules $N$ satisfying ${M\supsetneq N\supsetneq\mathfrak mM}$ correspond to one-dimensional subspaces of $M/\mathfrak mM$, and hence can be parametrized by $\mathbb P(M/\mathfrak mM)\cong\mathbb P^1$. Since k is infinite, there are infinitely many such submodules N.

Suppose $N$ is one of these submodules and $N$ is not cyclic. By Corollary~\ref{filtration}, ${\dim_{\Bbbk}(N/\mathfrak mN)}$ equals 2. Hence, by Lemma~\ref{line_criteria}, the submodules $L$ satisfying $\mathfrak mN\subsetneq L\subsetneq N$ form a projective line $\ell_N$. Since $\dim_{\Bbbk}N=\dim_{\Bbbk}M-1$ and $\dim_{\Bbbk}(N/\mathfrak mN)=2$, every such $L$ has dimension $\dim_{\Bbbk}M-2$. Thus all lines $\ell_N$ lie in the variety of $(\dim_{\Bbbk}M-2)$-dimensional submodules of $M$.

We claim that distinct non-cyclic submodules $N$ determine distinct lines $\ell_N$. Indeed, suppose that $\ell_{N_1}=\ell_{N_2}$ and choose two distinct points $L_1$ and $L_2$ on this line. Then $L_1,L_2\subset N_i$ and both have codimension $1$ in $N_i$, for $i=1,2$. Since $L_1\neq L_2$, we have $L_1+L_2=N_i$. Hence
$$
N_1=L_1+L_2=N_2.
$$
Thus the map $N\mapsto\ell_N$ is injective on the set of non-cyclic
submodules $N$ satisfying the inclusions
${M\supsetneq N\supsetneq\mathfrak mM}$.

Since $M$ is 1-parameter, the variety of $(\dim_{\Bbbk}M-2)$-dimensional submodules of $M$ has dimension at most $1$. Such a variety can contain only finitely many projective lines. Therefore there are only finitely many non-cyclic submodules $N$ satisfying $M\supsetneq N\supsetneq\mathfrak mM$.

On the other hand, there are infinitely many submodules between $\mathfrak mM$ and $M$. Hence at least one of them is cyclic. Thus there exists $x\in M$ such that
$
M\supsetneq\mathbf A x\supsetneq\mathfrak mM.
$
\end{proof}

\begin{lemma} \label{xm_mM}
Let $M$ be a non-cyclic 1-parameter  $\mathbf A$-module and $\mathbf A x\subset M$ be a cyclic submodule of codimension $1$. Then $\mathfrak m x=\mathfrak mM.$
\end{lemma}
\begin{proof}
Since $\mathbf A x$ is a cyclic hyperplane, we have
$\dim_{\Bbbk}\mathfrak m x =\dim_{\Bbbk}\mathbf A x-1  =\dim_{\Bbbk}M-2$.
By Corollary~\ref{filtration}, since $M$ is non-cyclic, we also have
$\dim_{\Bbbk}\mathfrak mM=\dim_{\Bbbk}M-2$.
Finally, $\mathfrak m x\subseteq\mathfrak mM$ by definition, so equality
of dimensions implies $\mathfrak mM=\mathfrak m x$.
\end{proof}

\begin{corollary} \label{second_addititonal_huge_module}
Let $M$ be a non-cyclic 1-parameter  $\mathbf A$-module, and let $\mathbf A x\subset M$ be a cyclic submodule of codimension $1$. Then there exists $y\in M$ such that $\mathbf A y$ is a hyperplane in $M$ and $M=\mathbf A x+\mathbf A y$.
\end{corollary}
\begin{proof}
By the proof of Proposition~\ref{huge_cyclic_submodule}, among the submodules $N$ satisfying $\mathfrak mM\subsetneq N\subsetneq M$, only finitely many are non-cyclic, while there are infinitely many such submodules. Hence we may choose a cyclic submodule $\mathbf A y\neq\mathbf A x$ of codimension $1$ in $M$. Since $\mathbf A x/\mathfrak mM$ and $\mathbf A y/\mathfrak mM$ are distinct one-dimensional subspaces of the two-dimensional space $M/\mathfrak mM$, they span $M/\mathfrak mM$. Therefore $M=\mathbf A x+\mathbf A y$.
\end{proof}

Assume now that $M$ is faithful. By Proposition~\ref{huge_cyclic_submodule}, choose $x\in M$ such that ${\operatorname{codim}_M\mathbf A x=1}$, and set $I_x \doteqdot \operatorname{Ann}(x)$.

\begin{proposition} \label{tame_ideals_and_submodules}
The modules $I_x$ and $\mathbf A/I_x$ are 1-parameter  as $\mathbf A$-modules. Moreover, $\mathbf A/I_x$ is 1-parameter  as a module over itself.
\end{proposition}
\begin{proof}
We have an isomorphism of $\mathbf A$-modules
$
\mathbf A/I_x\cong\mathbf A x,
$
and $\mathbf A x$ is a submodule of $M$. Hence $\mathbf A/I_x$ is 1-parameter  by Proposition~\ref{one_param_subfactors}.

By Corollary~\ref{second_addititonal_huge_module}, choose $y\in M$ such that $M=\mathbf A x+\mathbf A y$ and $\operatorname{codim}_M\mathbf A y=1$. Consider the $\mathbf A$-linear map $I_x\rightarrow M,  i\mapsto iy.$
Its image is the submodule $I_xy$. This map is injective: indeed, if $iy=0$, then also $ix=0$ by the definition of $I_x$. Since $x$ and $y$ generate $M$, the element $i$ annihilates $M$. As $M$ is faithful, this implies $i=0$. Thus $I_x\cong I_xy$ as $\mathbf A$-modules. Since $I_xy$ is a submodule of $M$, Proposition~\ref{one_param_subfactors} implies that $I_x$ is 1-parameter.

Finally, the $\mathbf A/I_x$-submodules of $\mathbf A/I_x$ are precisely its $\mathbf A$-submodules, since the action of $\mathbf A$ on $\mathbf A/I_x$ factors through $\mathbf A/I_x$. Therefore $\mathbf A/I_x$ is 1-parameter  as a module over itself.
\end{proof}

\begin{lemma} \label{I_in_soc_and_dimenshion_I}
We have $I_x\subseteq\operatorname{Soc}(\mathbf A)$ and
$\dim_{\Bbbk} I_x\leq 2$.
\end{lemma}
\begin{proof}
Since $M$ is faithful, it is enough to show that $\mathfrak m I_x$
annihilates $M$. Equivalently, it is enough to prove that
$I_x(\mathfrak mM)=0$. By Lemma~\ref{xm_mM}, we have
$\mathfrak m x=\mathfrak mM$, and therefore
$I_x(\mathfrak mM)=I_x(\mathfrak m x)=\mathfrak m(I_xx)=0$. Since $M$ is faithful,
$\mathfrak m I_x=0$, and hence
$I_x\subseteq\operatorname{Soc}(\mathbf A)$.

For the inequality, since $I_x$ is 1-parameter, Corollary~\ref{filtration}
gives $\dim_{\Bbbk}I_x = \dim_{\Bbbk}(I_x/\mathfrak m I_x) \leq 2$,
because $\mathfrak m I_x=0$.
\end{proof}

\begin{proposition}
 \label{restrictions_onto_algebra}
Suppose that the algebra $\mathbf A$ has an ideal $I$ such that the
$\mathbf A$-modules $I$ and $\mathbf A/I$ are 1-parameter, and let
$J_2\subseteq J_1$ be ideals of $\mathbf A$. Then the $\mathbf A$-module
$J_1/J_2$ can be generated by at most $4$ elements and
$\dim_{\Bbbk}\operatorname{Soc}(J_1/J_2)\leq 4$.
\end{proposition}
\begin{proof}
Consider the exact sequence
$$
0\longrightarrow L_1\longrightarrow L_2\longrightarrow L_3\longrightarrow 0,
$$
where
$
L_1=(J_1\cap I)/(J_2\cap I),\quad L_2=J_1/J_2,\quad L_3=(J_1+I)/(J_2+I).
$
The module $L_1$ is a subfactor of $I$, while $L_3\cong((J_1+I)/I)/((J_2+I)/I)$
is a subfactor of $\mathbf A/I$. Hence, by Proposition~\ref{one_param_subfactors}, both $L_1$ and $L_3$ are 1-parameter.

Recall that for any ring $R$, ideal $\mathfrak a\subseteq R$, and $R$-module $X$, there are natural isomorphisms $X/\mathfrak aX\cong X\otimes_R R/\mathfrak a, 
(0:_X\mathfrak a)\cong\operatorname{Hom}_R(R/\mathfrak a,X).$
Applying the first isomorphism with $R=\mathbf A$ and $\mathfrak a=\mathfrak m$, and using the right exactness of $-\otimes_{\mathbf A}\Bbbk$, we obtain an exact sequence
$$
L_1/\mathfrak mL_1\longrightarrow L_2/\mathfrak mL_2\longrightarrow L_3/\mathfrak mL_3\longrightarrow 0.
$$
Therefore, by Corollary~\ref{filtration},
$${\dim_{\Bbbk}L_2/\mathfrak mL_2\leq
\dim_{\Bbbk}L_1/\mathfrak mL_1+
\dim_{\Bbbk}L_3/\mathfrak mL_3\leq 4}.$$ Since ${\operatorname{dim}_{\Bbbk}L_2/\mathfrak mL_2}$ is the minimal number of generators of $L_2$, the module $J_1/J_2$ can be generated by at most $4$ elements.

For the socle, using $ \operatorname{Soc}(X)=(0:_X\mathfrak m)\cong\operatorname{Hom}_{\mathbf A}(\Bbbk,X)$
and the left exactness of $\operatorname{Hom}_{\mathbf A}(\Bbbk,-)$, we obtain an exact sequence
$$
0\longrightarrow\operatorname{Soc}(L_1)\longrightarrow\operatorname{Soc}(L_2)\longrightarrow\operatorname{Soc}(L_3).
$$
Hence, by Corollary~\ref{filtration},
$$\dim_{\Bbbk}\operatorname{Soc}(L_2)\leq
\dim_{\Bbbk}\operatorname{Soc}(L_1)+
\dim_{\Bbbk}\operatorname{Soc}(L_3)\leq 4.$$ Thus we obtain ${\dim_{\Bbbk}\operatorname{Soc}(J_1/J_2)\leq 4}$.
\end{proof}

\begin{theorem} \label{special_restrictiouns}
Let $\mathbf A$ be an algebra admitting a faithful 1-parameter module.
Then $\mathbf A$ can be generated by at most four elements and
$\dim_{\Bbbk}\operatorname{Soc}(\mathbf A)\leq 4$.
\end{theorem}
\begin{proof}
The minimal number of generators of $\mathbf A$ as a $\Bbbk$-algebra
is equal to $\dim_{\Bbbk}(\mathfrak m/\mathfrak m^2)$. Let $M$ be a faithful 1-parameter $\mathbf A$-module. If $M$ is cyclic, then $M\cong\mathbf A$ as $\mathbf A$-modules. Hence the regular module $\mathbf A$ and its submodule $\mathfrak m$ are 1-parameter by Proposition~\ref{one_param_subfactors}. Applying Corollary~\ref{filtration} to $\mathfrak m$ and $\mathbf A$, respectively, gives $\dim_{\Bbbk}(\mathfrak m/\mathfrak m^2)\leq2$ and $\dim_{\Bbbk}\operatorname{Soc}(\mathbf A)\leq2$, so the assertion holds in this case.

Suppose now that $M$ is not cyclic. By Proposition~\ref{huge_cyclic_submodule}, choose $x\in M$ such that $\mathbf A x$ has codimension $1$ in $M$, and set $I=I_x=\operatorname{Ann}(x)$. By Proposition~\ref{tame_ideals_and_submodules}, both $I$ and $\mathbf A/I$ are 1-parameter as $\mathbf A$-modules.

Taking $J_1=\mathfrak m$ and $J_2=0$ in Proposition~\ref{restrictions_onto_algebra}, we see that the ideal $\mathfrak m$ can be generated by at most $4$ elements. Hence $\dim_{\Bbbk}\mathfrak m/\mathfrak m^2\leq 4,$ so the algebra $\mathbf A$ is generated by at most $4$ elements. Taking instead $J_1=\mathbf A$ and $J_2=0$, we obtain $\dim_{\Bbbk}\operatorname{Soc}(\mathbf A)\leq 4.$
\end{proof}

\begin{example}\label{ex:four-generators}
We give an example of a faithful 1-parameter module over an algebra that requires four generators and has a four-dimensional socle. Let $M=U\oplus W$, where $U$ and $W$ have bases
$u_1,u_2$ and $w_1,w_2$, respectively.
Consider the algebra
$$
\mathbf A=
\Bbbk[x_1,x_2,x_3,x_4]/(x_i x_j\mid 1\leq i,j\leq 4).
$$
Define the actions of its generators by the following table:
$$
\begin{array}{c|cccc}
    & u_1 & u_2 & w_1 & w_2\\
\hline
x_1 & w_1 & 0   & 0   & 0\\
x_2 & w_2 & 0   & 0   & 0\\
x_3 & 0   & w_1 & 0   & 0\\
x_4 & 0   & w_2 & 0   & 0
\end{array}
$$
The module $M$ is faithful, since the four displayed operators
are linearly independent.
Since $\mathfrak m=(x_1,x_2,x_3,x_4)$, we have $\mathfrak m v=W$ for every $v\in M\setminus W.$
Hence the submodules of $M$ can be described as follows:
\begin{enumerate}
\renewcommand{\labelenumi}{(\arabic{enumi})}
\item The one-dimensional submodules are precisely the lines in $W$.
\item The only two-dimensional submodule is $W$.
\item The three-dimensional submodules are precisely the subspaces
containing $W$; they correspond to the lines in $M/W$.
\end{enumerate}
Thus $\operatorname{Sub}_1(M)$ and $\operatorname{Sub}_3(M)$ are
isomorphic to $\mathbb P^1$, whereas the submodule varieties of
dimensions zero, two, and four are singletons.
Therefore $M$ is 1-parameter.
\end{example}
We discuss algebras requiring four generators in more detail in Section~\ref{sec:four-generators}. The author is not aware of the exact bound on the number of generators of an algebra admitting a faithful k-parameter module for arbitrary k.

\section{The cyclic modules} \label{sec:cyclic-case}

In this section we consider the cyclic case. A faithful cyclic A-module M is isomorphic to A as an A-module. Thus our problem is to determine which algebras $\mathbf A$ are 1-parameter  as modules over themselves.

Recall that the modality of an action of a connected algebraic
group $G$ on a variety $X$ is defined by
$$
\operatorname{mod}(G:X)
=
\max_Y\left(
\dim Y-\max_{y\in Y}\dim(G\cdot y)
\right),
$$
where $Y$ ranges over all irreducible $G$-invariant locally closed
subvarieties of $X$.

The Hassett--Tschinkel correspondence establishes a bijection between
isomorphism classes of $(n+1)$-dimensional local commutative algebras
and equivalence classes of effective $\mathbb G_a^n$-actions on
$\mathbb P^n$ with an open orbit
\cite[Proposition~2.15]{HassettTschinkel}.
Here equivalence of actions allows a change of projective coordinates
and an automorphism of $\mathbb G_a^n$.

For a local algebra $\mathbf A$, the corresponding action is realized
on $\mathbb P(\mathbf A)$. We denote its modality by
$\operatorname{mod}(\mathbf A)$. It is the maximum number of independent
parameters in an algebraic family of pairwise distinct orbits
\cite[Section~1.6]{ArzhantsevZaitseva}.
It coincides with the modality of the multiplication action
of $\mathbf A^\times$ on $\mathbf A$.

\begin{lemma}
If the regular $\mathbf A$-module is 1-parameter, then
$\operatorname{mod}(\mathbf A)\leq 1$.
\end{lemma}

\begin{proof}
Put $G=\mathbf A^\times$. For every $a\in\mathbf A$, the orbit
$G\cdot a$ consists of all generators of the principal ideal
$\mathbf Aa$. By Nakayama's Lemma, the generators of a nonzero
principal ideal $I$ form the open subset $I\setminus\mathfrak mI$.
Hence $\dim(G\cdot a)=\dim_{\Bbbk}\mathbf Aa$.

Let $Y\subseteq\mathbf A$ be an irreducible $G$-invariant locally
closed subvariety, and put
$$
r=\max_{a\in Y}\dim(G\cdot a).
$$
Replacing $Y$ by its invariant dense open subset consisting of
orbits of dimension $r$, we may assume that
$\dim_{\Bbbk}\mathbf Aa=r$ for every $a\in Y$.
This does not change $\dim Y-r$.

The map $\varphi:Y\rightarrow\operatorname{Sub}_r(\mathbf A),
 a\mapsto\mathbf Aa,$ is a morphism: the matrix of multiplication by $a$ has entries linear in the coordinates of $a$ and constant rank $r$ on $Y$. Since $Y$ is $G$-invariant, the fibers of $\varphi$ are precisely
the $G$-orbits, each of dimension $r$.
The fiber dimension inequality applied to
$Y\to\overline{\varphi(Y)}$ gives $\dim Y-r \leq\dim\overline{\varphi(Y)}
\leq\dim\operatorname{Sub}_r(\mathbf A) \leq1.$
Taking the maximum over all such $Y$ proves the assertion.
\end{proof}

Consequently, every 1-parameter algebra occurs among the algebras
of modality zero or one.

The algebras of modality zero are precisely the one-generated local algebras
$\Bbbk[x]/(x^{n+1})$. It remains to consider the algebras of modality one. By the classification of Arzhantsev and Sharoyko~\cite[Theorem~3.1]{ArzhantsevSharoyko}, they are precisely
$$A_{a,b},\qquad B_{a,b},\qquad C_a,\qquad C_a^1,\qquad
C_a^2,\qquad C_a^3,\qquad D,\qquad E,$$
where

\begin{center}
\begingroup
\small
\renewcommand{\arraystretch}{1.4}
\setlength{\tabcolsep}{3pt}
\begin{tabular}{cc}
$\displaystyle A_{a,b}=
\Bbbk[x,y]/(x^{a+1},y^{b+1},xy),
a\geq b\geq1$;
&
$\displaystyle B_{a,b}=
\Bbbk[x,y]/(xy,x^a-y^b),
a\geq b\geq2$;
\\
$\displaystyle C_a=
\Bbbk[x,y]/(x^{a+1},y^2-x^3),
a\geq3$;
&
$\displaystyle C_a^1=
\Bbbk[x,y]/(x^{a+1},y^2-x^3,x^ay),
a\geq3$;
\\
$\displaystyle C_a^2=
\Bbbk[x,y]/(x^{a+1},y^2-x^3,x^{a-1}y),
a\geq3$;
&
$\displaystyle C_a^3=
\Bbbk[x,y]/(y^2-x^3,x^{a-2}y),
a\geq4$;
\\
$\displaystyle D=\Bbbk[x,y]/(x^3,y^2)$;
&
$\displaystyle E=\Bbbk[x,y]/(x^3,y^2,x^2y)$.
\\
\end{tabular}
\endgroup
\end{center}

We will show that, in fact, every algebra in this list is 1-parameter. 

\begin{theorem}
Every algebra of modality one is 1-parameter.
\end{theorem}

\begin{proof}
It is sufficient to prove the statement for the algebras $A_{a,b}$ and $C_a$. Indeed, $B_{a,b}$ is a quotient of $A_{a,b}$, while $C_a^1$, $C_a^2$, and $C_a^3$ are quotients of $C_a$, and $D$ and $E$ are quotients of $C_3$. 
First consider
$A_{a,b}=\Bbbk[x,y]/(x^{a+1},y^{b+1},xy).$
Its 1-parameter  property follows directly from Lemma~\ref{line_criteria}. 
The maximal ideal of $A_{a,b}$ has the vector space decomposition
$\mathfrak m=X\oplus Y$, where
$X=\langle x,\ldots,x^a\rangle_{\Bbbk}$ and
$Y=\langle y,\ldots,y^b\rangle_{\Bbbk}$.
Every nonzero ideal contained in $X$ is of the form $(x^r)$ for some $1\leq r\leq a$, and similarly every nonzero ideal contained in $Y$ is of the form $(y^s)$ for some $1\leq s\leq b$. These ideals, together with $0$ and $A_{a,b}$, form a finite set.

Now let $J$ be a proper ideal contained in neither $X$ nor $Y$. Let $r$ and $s$ be the smallest exponents occurring with nonzero coefficients in the $x$- and $y$-components of elements of $J$, respectively. By definition,
$J\subseteq(x^r,y^s)$.
Choose an element of $J$ of the form $x^r u(x)+q(y)$, where $u(0)\neq0$. Since $xy=0$, multiplication by $x$ gives $x^{r+1}u(x)\in J$. As $u(x)$ is invertible, we obtain $x^{r+1}\in J$. Similarly, $y^{s+1}\in J$. Hence
$(x^{r+1},y^{s+1})\subseteq J\subseteq(x^r,y^s)$ and $\dim (x^{r},y^{s}) - \dim (x^{r+1},y^{s+1}) = 2$.
Since there are only finitely many possible pairs $(r,s)$, Lemma~1 implies that $A_{a,b}$ is 1-parameter.

Now consider
$C_a=\Bbbk[x,y]/(x^{a+1},y^2-x^3).$
There is an isomorphism
$$
C_a\cong
\Bbbk[v^2,v^3]/(v^{2a+2}).
$$
The assignments $x\mapsto v^2$, $y\mapsto v^3$ respect the defining relations of $C_a$ and hence induce a surjective homomorphism $C_a\to\Bbbk[v^2,v^3]/(v^{2a+2})$. Since $C_a$ is spanned by ${1,x,\ldots,x^a}$, ${y,xy,\ldots,x^ay}$, its dimension is at most $2a+2$, while the target has basis $1,v^2,\ldots,v^{2a+1},v^{2a+3}$ and therefore dimension $2a+2$. Thus this homomorphism is an isomorphism.

For $2\leq r\leq2a$, put
$$L_r \doteqdot\langle v^r,v^{r+1},\ldots,v^{2a+1},v^{2a+3}\rangle_{\Bbbk} \quad
N_r \doteqdot\langle v^{r+2},v^{r+3},\ldots,v^{2a+1},v^{2a+3}\rangle_{\Bbbk}.$$
Both $N_r$ and $L_r$ are ideals of $C_a$, and
$\dim_{\Bbbk}L_r-\dim_{\Bbbk}N_r=2.$
Here the relation $v^{2a+2}=0$ only affects the last pair: for $r=2a$ we have
$N_{2a}=\langle v^{2a+3}\rangle_{\Bbbk},$
so the dimension difference is still equal to $2$.

Let $J\subseteq C_a$ be a nonzero proper ideal and let $r$ be the smallest exponent occurring with a nonzero coefficient in an element of $J$. Suppose first that $2\leq r\leq2a$. Then clearly $J\subseteq L_r$. Choose
$u=v^r+\alpha_{r+1}v^{r+1}+\cdots\in J.$
Multiplying $u$ successively by elements
$v^2,v^3,\ldots\in\Bbbk[v^2,v^3]$
and eliminating terms of higher degree, starting from the highest nonzero degree, gives
$v^{r+2},v^{r+3},\ldots,v^{2a+1},v^{2a+3}\in J.$
Hence $N_r\subseteq J\subseteq L_r.$

The remaining possibilities give only finitely many ideals. If the smallest exponent is $2a+1$, multiplication by $v^2$ shows that the ideal is
$\langle v^{2a+1},v^{2a+3}\rangle_{\Bbbk};$
if it is $2a+3$, the ideal is $\langle v^{2a+3}\rangle_{\Bbbk}.$
Together with $0$ and $C_a$ itself, these form a finite exceptional set.

Thus every ideal of $C_a$ either lies between one of finitely many pairs
$N_r\subseteq L_r$ whose dimensions differ by $2$, or belongs to a finite exceptional set. By applying Lemma~\ref{line_criteria}, we conclude that $C_a$ is 1-parameter. 
\end{proof}

\section{One generator} \label{sec:one-generator}

The main result of this section is a classification of faithful 1-parameter  modules over algebras generated by one element. We now consider the case when $\mathbf A$ is generated by one element as a $\Bbbk$-algebra. Since $\mathbf A$ is finite-dimensional and local, we have
$\mathbf A\cong \Bbbk[x]/(x^{n+1})$
for some $n \geq 0$.

Thus the study of 1-parameter  modules over one-generated algebras reduces to the study of finite-dimensional modules over truncated polynomial algebras.

\begin{lemma} \label{not_tame_module_example}
The $\Bbbk[x]$-module $M=\Bbbk[x]/(x^2)\oplus\Bbbk[x]/(x^2)$ is not 1-parameter.
\end{lemma}

\begin{proof}
The module $M$ is not cyclic and has dimension $4$ over $\Bbbk$. Suppose that $M$ were 1-parameter. By Proposition~\ref{huge_cyclic_submodule}, $M$ would contain a cyclic submodule of codimension $1$, and hence of dimension $3$.

However, for every $v\in M$ we have $x^2v=0$. Therefore every cyclic submodule generated by $v$ is of the form $\Bbbk[x]v=\langle v,xv\rangle_{\Bbbk},$ and consequently has dimension at most $2$. Thus $M$ contains no cyclic submodule of codimension $1$, a contradiction.
\end{proof}

\begin{theorem}
Let $\mathbf A=\Bbbk[x]/(x^{n+1})$. Then every faithful 1-parameter 
$\mathbf A$-module is isomorphic, as an $\mathbf A$-module, to either
$\mathbf A$ or $\mathbf A\oplus\Bbbk$, where $\mathbf A$ acts on
$\Bbbk$ via the homomorphism
$\mathbf A\longrightarrow\mathbf A/\mathfrak m=\Bbbk$.
Conversely, both of these modules are faithful and 1-parameter.
\end{theorem}

\begin{proof}
Let $M$ be a faithful 1-parameter  $\mathbf A$-module. By the classification of finitely generated modules over the PID $\Bbbk[x]$, we have
$M\cong \Bbbk[x]/(x^{n_1})\oplus\cdots\oplus \Bbbk[x]/(x^{n_s}),$
where $1\leq n_i\leq n+1$. Since $M$ is faithful as an $\mathbf A$-module, at least one of the integers $n_i$ is equal to $n+1$. The socle of each summand $\Bbbk[x]/(x^{n_i})$ is one-dimensional. Hence
$\dim_{\Bbbk}\operatorname{Soc}(M)=s.$
Since $M$ is 1-parameter, Corollary~\ref{filtration} gives $s\leq2$.

If $s=1$, faithfulness implies $n_1=n+1$, and therefore
$M\cong\Bbbk[x]/(x^{n+1})=\mathbf A.$

Suppose now that $s=2$. After renumbering the summands, we may assume that ${n_1=n+1}$. If $n_2\geq2$, then both summands admit a quotient isomorphic to $\Bbbk[x]/(x^2)$, and therefore $M$ has a quotient
$
\Bbbk[x]/(x^2)\oplus\Bbbk[x]/(x^2).
$
By Proposition~\ref{one_param_subfactors}, every quotient of a 1-parameter  module is 1-parameter, whereas by Lemma~\ref{not_tame_module_example} the module above is not 1-parameter. This is a contradiction. Hence $n_2=1$ and 
${
M\cong\Bbbk[x]/(x^{n+1})\oplus\Bbbk
=\mathbf A\oplus\Bbbk.}
$

It remains to prove that both modules are 1-parameter. For $M=\mathbf A$, every submodule is an ideal of $\mathbf A$, and the ideals are precisely
$\mathbf A\supset(x)\supset(x^2)\supset\cdots\supset(x^n)\supset0.$
Thus $\mathbf A$ has only finitely many submodules and is 1-parameter.

Now let $M=\mathbf A\oplus\Bbbk,$
where $x$ acts trivially on the second summand. Put
${I_r=(x^r)\subseteq\mathbf A}$,   ${0\leq r\leq n+1},$
so that $I_{n+1}=0$. For every $0\leq r\leq n$ we have $I_{r+1}\subset I_r\oplus\Bbbk$
and
$\dim_{\Bbbk}(I_r\oplus\Bbbk)-\dim_{\Bbbk}I_{r+1}=2.$

Let $N\subseteq M$ be an $\mathbf A$-submodule, and let
$\pi:M\to\mathbf A$
be the natural projection. If $\pi(N)=I_r\neq0$, then
$N\subseteq I_r\oplus\Bbbk.$
Moreover, since $x$ acts trivially on the second summand,
$xN=x\pi(N)=xI_r=I_{r+1},$
and hence
$I_{r+1}\subseteq N\subseteq I_r\oplus\Bbbk.$
If $\pi(N)=0$, then $N\subseteq\Bbbk$, and therefore
$0=I_{n+1}\subseteq N\subseteq I_n\oplus\Bbbk.$

Thus every submodule of $M$ lies between one of finitely many pairs
$I_{r+1}\subset I_r\oplus\Bbbk$
whose dimensions differ by $2$. By Lemma~\ref{line_criteria}, the module $\mathbf A\oplus\Bbbk$ is 1-parameter.

Finally, both $\mathbf A$ and $\mathbf A\oplus\Bbbk$ are faithful, since the first summand $\mathbf A$ is faithful.
\end{proof}

\section{Four generators} \label{sec:four-generators}

In this section, we classify algebras $\mathbf A$ that admit a faithful 1-parameter module and whose minimal number of generators as a $\Bbbk$-algebra is four. By Theorem~\ref{special_restrictiouns}, this is the extremal case. Recall that the minimal number of generators of $\mathbf A$ as a $\Bbbk$-algebra is equal to $\dim_{\Bbbk}\mathfrak m/\mathfrak m^2$. For convenience, throughout this section we use the notation ${\mu(\mathbf A)=\dim_{\Bbbk}\mathfrak m/\mathfrak m^2}$.

\begin{theorem}\label{four_generator_classification}
Let $\mathbf A$ be a finite-dimensional commutative local algebra
over $\Bbbk$ with $\mu(\mathbf A)=4$. Then $\mathbf A$ admits a
faithful $1$-parameter module if and only if it is isomorphic to one
of the algebras listed in Table~\ref{tab:four_generator_classification}.
The listed algebras are pairwise non-isomorphic.
\end{theorem}

\begin{table}[htbp]
\centering
\caption{Local algebras with four generators admitting a faithful
$1$-parameter module}
\label{tab:four_generator_classification}
\renewcommand{\arraystretch}{1.5}
\begin{tabular}{c}
$\displaystyle A_{a,b,1,1} =
\frac{\Bbbk[x,y,z,t]}
{(x^{a+1},y^{b+1},xy,z^2,t^2,zt,xz,yz,xt,yt)},
a\geq b\geq 1$;
\\[10pt]
\noalign{\vskip 6pt}
$\displaystyle C_{a,1,1}^1 =
\frac{\Bbbk[x,y,z,t]}
{(x^{a+1},y^2-x^3,x^ay,z^2,t^2,zt,xz,yz,xt,yt)},
a\geq 3$;
\\[10pt]
\noalign{\vskip 6pt}
$\displaystyle C_{a,1,1}^2 =
\frac{\Bbbk[x,y,z,t]}
{(x^{a+1},y^2-x^3,x^{a-1}y,z^2,t^2,zt,xz,yz,xt,yt)},
a\geq 3$;
\\[10pt]
\noalign{\vskip 6pt}
$\displaystyle E_{1,1} =
\frac{\Bbbk[x,y,z,t]}
{(x^3,y^2,x^2y,z^2,t^2,zt,xz,yz,xt,yt)}$.
\\
\end{tabular}
\end{table}

Note that the algebra constructed in Example~\ref{ex:four-generators} is precisely $A_{1,1,1,1}$. Moreover, all the algebras listed in the theorem are obtained from precisely those algebras that are 1-parameter as modules over themselves by adjoining two additional generators whose products with every element of the maximal ideal vanish. As we shall see below, these are precisely the non-Gorenstein algebras among those that are 1-parameter as modules over themselves.

We first establish necessary conditions. Let $M$ be a faithful
1-parameter $\mathbf A$-module, where $\mu(\mathbf A)=4$.
The module $M$ is non-cyclic: otherwise faithfulness would give
$M\cong\mathbf A$, and Corollary~\ref{filtration}, applied to
the 1-parameter submodule $\mathfrak m$, would imply
$\mu(\mathbf A)\leq2$. 
By Proposition~\ref{huge_cyclic_submodule}, choose $x\in M$ such that
$\mathbf A x$ has codimension $1$ in $M$, and put
${I\doteqdot I_x=\operatorname{Ann}(x)}$.

\begin{proposition} \label{special_intersection}
Suppose that $\mu(\mathbf A)=4$. Then $$
\dim_{\Bbbk}I=2,\ \mu(\mathbf A/I)=2,\ I\cap\mathfrak m^2=0.$$
In particular, the natural map $I\to\mathfrak m/\mathfrak m^2$ is injective and identifies $I$ with a two-dimensional subspace of $\mathfrak m/\mathfrak m^2$.
\end{proposition}
\begin{proof}
We have
$$
\dim_{\Bbbk}{\mathfrak m}/{\mathfrak m^2}
= \dim_{\Bbbk}{\mathfrak m}/({\mathfrak m^2+I})
+\dim_{\Bbbk}{(\mathfrak m^2+I)}/{\mathfrak m^2}.
$$
The quotient $\mathfrak m/(\mathfrak m^2+I)$ is naturally
isomorphic to
$\mathfrak m_{\mathbf A/I}/\mathfrak m_{\mathbf A/I}^2$.
Hence the first summand equals $\mu(\mathbf A/I)$.
 By the second isomorphism theorem,
$$
({\mathfrak m^2+I})/{\mathfrak m^2}\cong {I}/({I\cap\mathfrak m^2}).
$$
Therefore
$$ 
4=\mu(\mathbf A) = \mu(\mathbf A/I)+ \dim_{\Bbbk}{I}/({I\cap\mathfrak m^2}).
$$
Since $\mathbf A/I$ is a 1-parameter  algebra, it can be generated by at most $2$ elements, then ${\mu(\mathbf A/I)\leq2}$. On the other hand, by Lemma~\ref{I_in_soc_and_dimenshion_I}, we have $\dim_{\Bbbk}I\leq2$, thus ${\dim_{\Bbbk}I/(I\cap\mathfrak m^2) \leq2}$.
Since the two summands above are both at most $2$ and their sum is $4$, both of them are equal to $2$. Thus
$$
\mu(\mathbf A/I)=2,\qquad
\dim_{\Bbbk}{I}/({I\cap\mathfrak m^2})=2.
$$
Together with $\dim_{\Bbbk}I\leq2$, this implies $\dim_{\Bbbk}I=2$ and $I\cap\mathfrak m^2=0.$
\end{proof}

\begin{proposition} \label{four_generator_splitting}
Assume that $\mu(\mathbf A)=4$. Then there exists a subalgebra $\mathbf B \subseteq\mathbf A$ such that $\mathbf B\cong\mathbf A/I$ and $\mathbf A=\mathbf B\oplus I$
as $\Bbbk$-vector spaces. In particular, $\mathbf A$ is isomorphic to $(\mathbf A/I)\oplus I$ as a $\Bbbk$-vector space, where $\mathbf A/I$ is realized as a subalgebra of $\mathbf A$.
\end{proposition}
\begin{proof}
By Proposition~\ref{special_intersection}, $\dim_{\Bbbk}I=2$, $\mu(\mathbf A/I)=2$, and $I\cap\mathfrak m^2=0$. Choose $p,q\in\mathfrak m$ such that
$$
{\mathfrak m}/{\mathfrak m^2} =
({I+\mathfrak m^2})/{\mathfrak m^2}
\oplus
\langle \overline p,\overline q\rangle_{\Bbbk},
$$
and set $\mathbf B\doteqdot \Bbbk[p,q]\subseteq\mathbf A$. Let $\pi:\mathbf A\to\mathbf A/I$ be the canonical projection. The classes of $\pi(p)$ and $\pi(q)$ form a basis of 
$
\mathfrak m(\mathbf A/I)/\mathfrak m(\mathbf A/I)^2,
$
and therefore generate $\mathbf A/I$ as a $\Bbbk$-algebra. Hence the restriction $\pi|_\mathbf B:\mathbf B\to\mathbf A/I$ is surjective.

We claim that $\mathbf B\cap I=0$. Let $b\in \mathbf B\cap I$. Since $I\subseteq\mathfrak m$, we have $b\in\mathfrak m$. As $\mathbf B=\Bbbk[p,q]$ and $p,q\in\mathfrak m$, the image of $b$ in $\mathfrak m/\mathfrak m^2$ lies in $\langle\overline p,\overline q\rangle_{\Bbbk}$. On the other hand, since $b\in I$, its image lies in $(I+\mathfrak m^2)/\mathfrak m^2$. By the choice of $p$ and $q$, these two subspaces intersect trivially. Hence $b\in\mathfrak m^2$, and therefore
$b\in I\cap\mathfrak m^2=0.$
Thus $\pi|_\mathbf B$ is injective, and consequently $\mathbf B\cong\mathbf A/I$.

Finally, $\mathbf B\cap I=0$, so $\mathbf B+I=\mathbf B\oplus I$. Moreover,
$$
\dim_{\Bbbk}(\mathbf B\oplus I)
=
\dim_{\Bbbk}(\mathbf A/I)+\dim_{\Bbbk}I
=
\dim_{\Bbbk}\mathbf A.
$$
Since $\mathbf B\oplus I\subseteq\mathbf A$, we conclude that $\mathbf A=\mathbf B\oplus I.$
\end{proof}

\begin{corollary} \label{four_generator_socle}
In the case $\mu(\mathbf A)=4$, we have $\operatorname{Soc}(\mathbf A)=I_x\oplus I_y$
and $\dim_{\Bbbk}\operatorname{Soc}(\mathbf A)=4.$
Moreover,
$
\dim_{\Bbbk}\operatorname{Soc}(\mathbf B)=2.
$
\end{corollary}
\begin{proof}
By Corollary~\ref{second_addititonal_huge_module}, we may choose $x,y\in M$ such that $M=\mathbf A x+\mathbf A y$ and both $\mathbf A x$ and $\mathbf A y$ have codimension $1$ in $M$. By Lemma~\ref{I_in_soc_and_dimenshion_I}, we have $I_x,I_y\subseteq\operatorname{Soc}(\mathbf A)$, and in the case $\mu(\mathbf A)=4$ both ideals have dimension $2$.

Moreover, $I_x\cap I_y=0$. Indeed, every element of $I_x\cap I_y$ annihilates both $x$ and $y$, and therefore annihilates $M$. Since $M$ is faithful, such an element must be zero. Hence $\dim_{\Bbbk}(I_x\oplus I_y)=4.$
On the other hand, by Theorem~\ref{special_restrictiouns}, $\dim_{\Bbbk}\operatorname{Soc}(\mathbf A)\leq4$. Therefore we have
$ \operatorname{Soc}(\mathbf A)=I_x\oplus I_y $
and $\dim_{\Bbbk}\operatorname{Soc}(\mathbf A)=4.$

Recall that
$
\mathbf A=\mathbf B\oplus I_x
$
as $\Bbbk$-vector spaces. Let $\mathfrak n$ be the maximal ideal of $\mathbf B$. Then
$
\mathfrak m=\mathfrak n\oplus I_x.
$
Since $I_x\subseteq\operatorname{Soc}(\mathbf A)$, we have $\mathfrak mI_x=0$, and in particular $\mathfrak nI_x=0$.

We claim that
$
\operatorname{Soc}(\mathbf B)=\operatorname{Soc}(\mathbf A)\cap\mathbf B.
$
Indeed, the inclusion $\operatorname{Soc}(\mathbf A)\cap\mathbf B\subseteq\operatorname{Soc}(\mathbf B)$ is immediate. Conversely, if $b\in\operatorname{Soc}(\mathbf B)$, then $b\in\mathfrak n$, so $\mathfrak nb=0$ and $I_xb=0$. Hence
$
\mathfrak mb=(\mathfrak n\oplus I_x)b=0,
$
and therefore $b\in\operatorname{Soc}(\mathbf A)$.

Thus $\operatorname{Soc}(\mathbf A)
=
I_x\oplus\operatorname{Soc}(\mathbf B).$
Since $\dim_{\Bbbk}\operatorname{Soc}(\mathbf A)=4$ and $\dim_{\Bbbk}I_x=2$, we obtain $\dim_{\Bbbk}\operatorname{Soc}(\mathbf B)=2.$
\end{proof}

\begin{proposition}\label{four_generator_necessity}
Let $\mathbf A$ be an algebra with $\mu(\mathbf A)=4$
admitting a faithful 1-parameter module.
Then $\mathbf A$ is isomorphic to one of the algebras
listed in Theorem~\ref{four_generator_classification}.
\end{proposition}

\begin{proof}
By Propositions~\ref{special_intersection}
and~\ref{four_generator_splitting}, there exist an ideal
$I\subseteq\mathbf A$ and a subalgebra $B\subseteq\mathbf A$
such that $ \mathbf A=B\oplus I$
as $\Bbbk$-vector spaces, where $\dim_{\Bbbk}I=2$ and
$B\cong\mathbf A/I$ is a 1-parameter algebra with $\mu(B)=2$.
By Corollary~\ref{four_generator_socle}, we also have
$\dim_{\Bbbk}\operatorname{Soc}(B)=2$ and $I\subseteq\operatorname{Soc}(\mathbf A).$

We have already determined all finite-dimensional local
1-parameter algebras in Section~\ref{sec:cyclic-case}.
It remains to select those whose socle has dimension two.
Since every algebra in this classification is 1-parameter
as a module over itself, Corollary~\ref{filtration} shows
that its socle has dimension at most two.
Moreover, a finite-dimensional local algebra is Gorenstein
if and only if its socle is one-dimensional.
Therefore the algebras from the classification with
two-dimensional socle are precisely the non-Gorenstein ones.

By the classification of Arzhantsev and Sharoyko, these are:

$$
\begin{gathered}
A_{a,b} =
\frac{\Bbbk[x,y]}{(x^{a+1},y^{b+1},xy)},
\quad a\geq b\geq1,
\quad
\operatorname{Soc}(A_{a,b})
=\langle x^a,y^b\rangle_{\Bbbk}
\\[10pt]
C_a^1 =
\frac{\Bbbk[x,y]}{(x^{a+1},y^2-x^3,x^ay)},
\quad a\geq3,
\quad
\operatorname{Soc}(C_a^1)
=\langle x^a,x^{a-1}y\rangle_{\Bbbk}
\\[10pt]
C_a^2 =
\frac{\Bbbk[x,y]}{(x^{a+1},y^2-x^3,x^{a-1}y)},
\quad a\geq3,
\quad
\operatorname{Soc}(C_a^2)
=\langle x^a,x^{a-2}y\rangle_{\Bbbk}
\\[10pt]
E =
\frac{\Bbbk[x,y]}{(x^3,y^2,x^2y)},
\quad
\operatorname{Soc}(E)
=\langle x^2,xy\rangle_{\Bbbk}.
\end{gathered}
$$

Thus $B$ is isomorphic to $A_{a,b}$, $C_a^1$, $C_a^2$,
or $E$. Since $I\subseteq\operatorname{Soc}(\mathbf A)$,
we have $\mathfrak mI=0$. In particular, $I^2=0$,
and the maximal ideal of $B$ annihilates $I$.

Choose a basis $z,t$ of $I$, and let $x,y$ be the generators
of $B$ in the corresponding presentation above.
The relations among $x$ and $y$ remain those of $B$, while
$$
z^2=t^2=zt=xz=yz=xt=yt=0.
$$
Since $\mathbf A=B\oplus I$ as $\Bbbk$-vector spaces,
the multiplication in $\mathbf A$ is completely determined
by the multiplication in $B$ and these vanishing products.
We therefore obtain the following possibilities:
$$
\begin{array}{c|c}
B & \mathbf A\\ \hline
A_{a,b}
&
A_{a,b,1,1}
=\dfrac{\Bbbk[x,y,z,t]}
{(x^{a+1},y^{b+1},xy,z^2,t^2,zt,xz,yz,xt,yt)}
\\[3ex]
C_a^1
&
C_{a,1,1}^1
=\dfrac{\Bbbk[x,y,z,t]}
{(x^{a+1},y^2-x^3,x^a y,z^2,t^2,zt,xz,yz,xt,yt)}
\\[3ex]
C_a^2
&
C_{a,1,1}^2
=\dfrac{\Bbbk[x,y,z,t]}
{(x^{a+1},y^2-x^3,x^{a-1}y,z^2,t^2,zt,xz,yz,xt,yt)}
\\[3ex]
E
&
E_{1,1}
=\dfrac{\Bbbk[x,y,z,t]}
{(x^3,y^2,x^2y,z^2,t^2,zt,xz,yz,xt,yt)}.
\end{array}
$$
These are precisely the algebras listed in
Theorem~\ref{four_generator_classification}.
\end{proof}

We now prove the converse by constructing a faithful 1-parameter  module for each algebra listed in Theorem~\ref{four_generator_classification}.

We begin with the algebra $A_{a,b}$ and construct a 1-parameter  $A_{a,b}$-module. We will then extend this structure to an $A_{a,b,1,1}$-module and prove that the resulting module is faithful.

Consider the $\Bbbk$-vector space
$
M=A_{a,b}\oplus\langle e\rangle_{\Bbbk}
$
and define the action of $A_{a,b}$ on $e$ by $ xe=x, ye=0. $
The defining relations of $A_{a,b}$ are respected, since ${xye=yxe=0}$, ${x^{a+1}e=0}$, ${y^{b+1}e=0}.$ Thus $M$ is a well-defined $A_{a,b}$-module.

\begin{proposition}
The $A_{a,b}$-module $M=A_{a,b}\oplus\langle e\rangle_{\Bbbk}$ is 1-parameter.
\end{proposition}
\begin{proof}
Let $N\subseteq M$ be a submodule. If $N\subseteq A_{a,b}$, then $N$ is an ideal of $A_{a,b}$, and this case is already covered by the 1-parameter  property of $A_{a,b}$.

Suppose now that $N\not\subseteq A_{a,b}$ and set $N'=N\cap A_{a,b}$. Since $M/A_{a,b}$ is one-dimensional, we may write
$N=N'\oplus\langle e+h\rangle_{\Bbbk},$
where
$h=\lambda+p(x)+q(y),\qquad p(0)=q(0)=0.$
Since $N$ is an $A_{a,b}$-submodule,
$x(e+h)=x(1+\lambda+p(x))\in N', \qquad y(e+h)=y(\lambda+q(y))\in N'.$

Suppose first that $\lambda\neq0,-1$. Then both $1+\lambda+p(x)$ and $\lambda+q(y)$ are invertible, and hence $x,y\in N'$. Thus $\mathfrak m_{A_{a,b}}\subseteq N'$. If $N'\neq A_{a,b}$, then $N'=\mathfrak m_{A_{a,b}}$, and therefore
$
\mathfrak m_{A_{a,b}}\subsetneq N\subsetneq M.
$

Now let $\lambda=0$. Then $1+p(x)$ is invertible, so $x\in N'$. Every proper ideal of $A_{a,b}$ containing $x$ is of the form $N'_r=(x,y^r), 1\leq r\leq b+1.$
For $r\geq2$, the condition $yq(y)\in N'_r$ implies
$
q(y)\equiv\alpha y^{r-1}\pmod{N'_r}
$
for some $\alpha\in\Bbbk$. Hence $N=N'_r\oplus\langle e+\alpha y^{r-1}\rangle_{\Bbbk}.$
If we put
$L_r=N'_r+\langle e,y^{r-1}\rangle_{\Bbbk},$
then $L_r$ is an $A_{a,b}$-submodule and $N'_r\subsetneq N\subsetneq L_r, \dim_{\Bbbk}L_r-\dim_{\Bbbk}N'_r=2.$
For $r=1$ we obtain the single submodule $\mathfrak m_{A_{a,b}}\oplus\langle e\rangle_{\Bbbk}$, which already lies between $\mathfrak m_{A_{a,b}}$ and $M$.

Finally, let $\lambda=-1$. Then $-1+q(y)$ is invertible, so $y\in N'$. Every proper ideal containing $y$ is of the form $N''_r=(y,x^r), 1\leq r\leq a+1.$
For $r\geq2$, the condition $xp(x)\in N''_r$ implies $p(x)\equiv\alpha x^{r-1}\pmod{N''_r}.$
Thus $N=N''_r\oplus\langle e-1+\alpha x^{r-1}\rangle_{\Bbbk}.$
Setting $L'_r=N''_r+\langle e-1,x^{r-1}\rangle_{\Bbbk},$
we again obtain $ N''_r\subsetneq N\subsetneq L'_r, \dim_{\Bbbk}L'_r-\dim_{\Bbbk}N''_r=2.$
The case $r=1$ gives a point on the projective line corresponding to
$\mathfrak m_{A_{a,b}}\subset M.$

Thus every submodule of $M$ not contained in $A_{a,b}$ either belongs to one of finitely many families of submodules lying between a fixed pair whose dimensions differ by $2$, or is one of finitely many exceptional submodules. By Lemma~\ref{line_criteria}, each such family is a projective line. Since the submodules contained in $A_{a,b}$ already form varieties of dimension at most $1$, adjoining finitely many projective lines and finitely many points does not increase the dimension beyond $1$. Therefore $M$ is 1-parameter.
\end{proof}

We now extend the $A_{a,b}$-module structure on $M$ to an $A_{a,b,1,1}$-module structure. Recall that
$M=A_{a,b}\oplus\langle e\rangle_{\Bbbk},$
with $xe=x, ye=0.$ We choose the action of $I=\langle z,t\rangle_{\Bbbk}$ so that $IM\subseteq\operatorname{Soc}(M)$. 
Let $z$ and $t$ act trivially on the submodule $A_{a,b}\subset M$, and define
$ze=x^a, te=y^b.$
We claim that this defines a well-defined $A_{a,b,1,1}$-module structure on $M$.

The defining relations involving only $x$ and $y$ have already been checked. For the remaining relations, it is enough to check their action on $e$, since $z$ and $t$ act trivially on $A_{a,b}$. We have $x(ze)=x^{a+1}=0=z(xe), y(ze)=yx^a=0=z(ye),$
and similarly $x(te)=xy^b=0=t(xe), y(te)=y^{b+1}=0=t(ye).$
Moreover, $z^2e=z(x^a)=0$, $t^2e=t(y^b)=0$,
and
$zt\,e=z(y^b)=0=t(x^a)=tz\,e.$
Thus all defining relations of $A_{a,b,1,1}$ are satisfied.

Since every $A_{a,b,1,1}$-submodule of $M$ is, in particular, an $A_{a,b}$-submodule, for every $r$ the variety of  $r$-dimensional $A_{a,b,1,1}$-submodules is a closed subvariety of the variety of $r$-dimensional $A_{a,b}$-submodules. Since $M$ is 1-parameter  as an $A_{a,b}$-module, it follows that $M$ is 1-parameter  as an $A_{a,b,1,1}$-module.

It remains to check that this module is faithful. Let
$h=\lambda+p(x)+q(y)+\alpha z+\beta t\in A_{a,b,1,1},$
where $p(0)=q(0)=0$, and suppose that $h$ annihilates $M$. Applying $h$ to $1\in A_{a,b}\subset M$, we obtain
$0=h\cdot1=\lambda+p(x)+q(y).$
Hence $h=\alpha z+\beta t$. Applying $h$ to $e$, we get
$ 0=he=\alpha x^a+\beta y^b.$
The elements $x^a$ and $y^b$ are linearly independent in $A_{a,b}$, so $\alpha=\beta=0$. Therefore $h=0$, and hence $M$ is faithful.

Thus $A_{a,b,1,1}$ admits a faithful 1-parameter  module.

We now construct a faithful 1-parameter  module for $C_{a,1,1}^1$. We first observe that $C_a^1$ admits a convenient realization as a subalgebra of a truncated polynomial algebra. Namely,
$$
C_a^1=
\frac{\Bbbk[x,y]}{(x^{a+1},y^2-x^3,x^ay)}
\cong
\Bbbk[u^2,u^3]\subseteq\frac{\Bbbk[u]}{(u^{2a+2})},
$$
where the isomorphism is given by $x\mapsto u^2$ and $y\mapsto u^3$. Indeed, the defining relations are satisfied, and both algebras have dimension $2a+1$ over $\Bbbk$.

Set $M={\Bbbk[u]}/{(u^{2a+2})},$
and regard $M$ as a $C_a^1$-module by multiplication through the embedding above. As a  $\Bbbk$-vector space,
$M=C_a^1\oplus\langle u \rangle_{\Bbbk}.$

\begin{proposition}
The $C_a^1$-module $M$ is 1-parameter.
\end{proposition}
\begin{proof}
For $0\leq r\leq2a+1$, set
$N_r=\langle u^r,u^{r+1},\ldots,u^{2a+1}\rangle_{\Bbbk},$
and put $N_r=0$ for all $r\geq2a+2$. Each $N_r$ is a $C_a^1$-submodule of $M$.

Let $N\subseteq M$ be a nonzero submodule, and choose an element  
$${v=a_ru^r+a_{r+1}u^{r+1}+\cdots+a_{2a+1}u^{2a+1}\in N, a_r\neq0}$$,
with $r$ minimal. Clearly, $N\subseteq N_r$. We claim that $N_{r+2}\subseteq N$. Indeed, for every $s\geq r+2$, the element $u^{s-r}$ belongs to $\Bbbk[u^2,u^3]$, and hence
$u^{s-r}v=a_ru^s+\text{terms of higher degree}\in N.$
Starting with $s=2a+1$ and proceeding downwards, we obtain 
${u^{2a+1},u^{2a},...,u^{r+2}\in N}$.
Thus $N_{r+2}\subseteq N\subseteq N_r.$
For $0\leq r\leq2a$ we have
$\dim_{\Bbbk}N_r-\dim_{\Bbbk}N_{r+2}=2.$
The only remaining possibilities, namely $N=0$ and the submodule $N_{2a+1}$, give finitely many exceptional points. Hence every submodule of $M$ either lies between one of finitely many pairs $N_{r+2}\subset N_r$ whose dimensions differ by $2$, or belongs to a finite exceptional set. By Lemma~\ref{line_criteria}, $M$ is 1-parameter.
\end{proof} 

We now extend the $C_a^1$-module structure on $M=\Bbbk[u]/(u^{2a+2})$
to a $C_{a,1,1}^1$-module structure. As in the previous case, we choose the action of $I=\langle z,t\rangle_{\Bbbk}$ so that  ${IM\subseteq\operatorname{Soc}(M).}$
Since $\operatorname{Soc}(M)=\langle u^{2a},u^{2a+1}\rangle_{\Bbbk},$
let $z$ and $t$ act trivially on the submodule $C_a^1\subset M$ and define
$zu=u^{2a},\qquad tu=u^{2a+1}.$

We claim that this gives a well-defined $C_{a,1,1}^1$-module structure on $M$. The defining relations involving only $x$ and $y$ have already been checked. Since $x$ and $y$ act as multiplication by $u^2$ and $u^3$, respectively, while $z$ and $t$ act trivially on $C_a^1$, we have 
$x(zu)=u^{2a+2}=0=z(u^3)=z(xu),$
$y(zu)=u^{2a+3}=0=z(u^4)=z(yu),$  $x(tu)=u^{2a+3}=0=t(u^3)=t(xu),$
and
$y(tu)=u^{2a+4}=0=t(u^4)=t(yu).$
Moreover,
$z^2u=z(u^{2a})=0, t^2u=t(u^{2a+1})=0,$
and
$zt\,u=z(u^{2a+1})=0=t(u^{2a})=tz\,u.$
On the submodule $C_a^1\subset M$, all relations involving $z$ or $t$ hold automatically, since both $z$ and $t$ act trivially there. Thus all defining relations of $C_{a,1,1}^1$ are satisfied. Since every $C_{a,1,1}^1$-submodule of $M$ is, in particular, a $C_a^1$-submodule, and $M$ is 1-parameter  as a $C_a^1$-module, it follows that $M$ is 1-parameter  as a $C_{a,1,1}^1$-module. 

It remains to check faithfulness. Let $v=p(u^2,u^3)+\alpha z+\beta t\in C_{a,1,1}^1$
annihilate $M$. Applying $v$ to $1\in C_a^1\subset M$, we obtain
$0=v\cdot1=p(u^2,u^3),$
since $z$ and $t$ act trivially on $C_a^1$. Hence
$v=\alpha z+\beta t.$
Applying $v$ to $u$, we get $0=vu=\alpha u^{2a}+\beta u^{2a+1}.$
The elements $u^{2a}$ and $u^{2a+1}$ are linearly independent in $M$, so $\alpha=\beta=0$. Therefore $v=0$, and hence $M$ is faithful.

Thus $C_{a,1,1}^1$ admits a faithful 1-parameter  module.

The remaining cases, $C_a^2$ and $E$, admit realizations analogous to that of $C_a^1$. Namely,
$C_a^2\cong\Bbbk[u^2,u^3]\subseteq\Bbbk[u]/(u^{2a+1}),$
via $x\mapsto u^2$, $y\mapsto u^3$, and
$E\cong\Bbbk[u^2,u^3]\subseteq\Bbbk[u]/(u^6)$
via the same assignment. Let $z$ and $t$ act trivially on the corresponding subalgebra and set $zu=u^{2a-1}$, $tu=u^{2a}$ for $C_{a,1,1}^2$
and $zu=u^4$, $tu=u^5$ for $E_{1,1}$;
the same argument then applies. Thus $C_{a,1,1}^2$ and $E_{1,1}$ also admit faithful 1-parameter  modules.

\begin{corollary}\label{four_generator_existence}
Every algebra listed in Theorem~\ref{four_generator_classification}
admits a faithful 1-parameter module.
\end{corollary}

The final step in the classification is to show that the algebras in our list are pairwise non-isomorphic.

\begin{proposition}\label{four_generator_nonisomorphism}
The algebras $A_{a, b, 1, 1}$, $C_{a, 1, 1}^1$, $C_{a, 1, 1}^2$, $E_{1, 1}$ are pairwise non-isomorphic.

\end{proposition}

\begin{proof}
We first compare the Hilbert--Samuel sequences. For each algebra $\mathbf A$, set
$$
h_i(\mathbf A)=\dim_{\Bbbk}(\mathfrak m^i/\mathfrak m^{i+1}).
$$
The sequence $(h_i(\mathbf A))_{i\geq0}$ is the Hilbert--Samuel sequence of $\mathbf A$.

In every case $h_0(\mathbf A)=1$ and $h_1(\mathbf A)=4$. The remaining terms are
$$
\begin{aligned}
(h_i(A_{a,b,1,1}))_{i\geq2}
&=
(\underbrace{2,\ldots,2}_{b-1},
 \underbrace{1,\ldots,1}_{a-b},0,\ldots),\\
(h_i(C_{a,1,1}^1))_{i\geq2}
&=
(\underbrace{2,\ldots,2}_{a-1},0,\ldots),\\
(h_i(C_{a,1,1}^2))_{i\geq2}
&=
(\underbrace{2,\ldots,2}_{a-2},1,0,\ldots),\\
(h_i(E_{1,1}))_{i\geq2}
&=
(2,0,\ldots).
\end{aligned}
$$
Here a block with zero terms is omitted. These sequences distinguish
different parameter values within each family. The only pairs from
different families with the same Hilbert--Samuel sequence are
$$
A_{a,a,1,1}\ \text{and}\ C_{a,1,1}^1,\qquad
A_{a,a-1,1,1}\ \text{and}\ C_{a,1,1}^2,\qquad
A_{2,2,1,1}\ \text{and}\ E_{1,1}.
$$

To distinguish these pairs, consider the following property of $\mathbf A$:
$$
\text{there exists }
u\in\mathfrak m\setminus
\bigl(\mathfrak m^2+\operatorname{Soc}(\mathbf A)\bigr)
\text{ such that }u^2\in\mathfrak m^3.
$$
This property is preserved by isomorphisms. It holds for the algebras
of types $C_{a,1,1}^1$, $C_{a,1,1}^2$ and $E_{1,1}$: take $u=y$.
Indeed, $y^2=x^3\in\mathfrak m^3$ in the first two cases, while
$y^2=0$ in the third. Also $xy\notin\mathfrak m^3$ in each case,
which shows that
$y\notin\mathfrak m^2+\operatorname{Soc}(\mathbf A)$.

The property fails for the algebras of type $A_{a,b,1,1}$ appearing
in the three pairs above. In these cases $a,b\geq2$, and the classes
of $x$ and $y$ form a basis of
$\mathfrak m/(\mathfrak m^2+\operatorname{Soc}(\mathbf A))$.
Thus any element $u$ outside
$\mathfrak m^2+\operatorname{Soc}(\mathbf A)$ satisfies
$$
u^2\equiv\alpha^2x^2+\beta^2y^2
\pmod{\mathfrak m^3}
$$
for some $\alpha,\beta\in\Bbbk$ that are not both zero. The classes
of $x^2$ and $y^2$ are linearly independent in
$\mathfrak m^2/\mathfrak m^3$, so $u^2\notin\mathfrak m^3$.
Consequently, none of the three pairs is isomorphic.
\end{proof}

\begin{proof}[Proof of Theorem~\ref{four_generator_classification}]
Suppose that $\mu(\mathbf A)=4$ and $\mathbf A$ admits
a faithful 1-parameter module.
By Proposition~\ref{four_generator_necessity},
$\mathbf A$ is isomorphic to one of the algebras
listed in the statement.
Conversely, Corollary~\ref{four_generator_existence}
shows that every algebra in the list admits
a faithful 1-parameter module.
Finally, Proposition~\ref{four_generator_nonisomorphism}
shows that the listed algebras are pairwise non-isomorphic.
\end{proof}

The construction above also gives examples with two and three
generators. For $a\geq3$ and $i\in\{1,2\}$, the subalgebras of
$C_{a,1,1}^i$ generated by $x,y$ and by $x,y,z$ are $C_a^i$ and
$C_{a,1}^i$, respectively. The module constructed for $C_{a,1,1}^i$
remains faithful upon restriction to either subalgebra. It is
$1$-parameter over $C_a^i$ by construction, and the same holds over
$C_{a,1}^i$ because its submodule varieties are closed subvarieties
of the corresponding varieties over $C_a^i$.

A complete classification for $\mu(\mathbf A)=2$ or $3$ is more
delicate. For a faithful noncyclic $1$-parameter module, the argument
above splits off the annihilator ideal $I$ whenever
$I \cap \mathfrak m^2=0$. In the extremal case $\mu(\mathbf A)=4$, the
dimension count forces this intersection to vanish. For two or three
generators, the same count leaves open the possibility that
$I\cap\mathfrak m^2\ne0$.

\section*{Funding}
This article is an output of a research project (HSE-BR-2025-22)
implemented as part of the Basic Research Program at HSE University.

\end{document}